\documentclass[11pt]{article}
\usepackage[a4paper,margin=28mm]{geometry}
\usepackage[T1]{fontenc}
\usepackage[utf8]{inputenc}
\usepackage{lmodern,microtype}
\usepackage{amsmath,amssymb,amsthm}
\usepackage{xcolor}
\usepackage{enumitem}
\usepackage{authblk}
\usepackage{subcaption}
\usepackage{graphicx,placeins}
\usepackage{tikz}
\usetikzlibrary{calc,positioning}
\usepackage[hidelinks,unicode]{hyperref}

\newtheorem{theorem}{Theorem}
\newtheorem{Lemma}[theorem]{Lemma}
\newtheorem{proposition}[theorem]{Proposition}
\newtheorem{corollary}[theorem]{Corollary}

\newtheorem{remark}[theorem]{Remark}

\makeatletter
\let\bibfilter@originalcitation\citation
\def\citation#1{%
  \bibfilter@originalcitation{#1}%
  \@for\bibfilter@key:=#1\do{%
    \expandafter\gdef\csname bibfilter@cited@\bibfilter@key\endcsname{}%
  }%
}
\newcommand{\citedbibitem}[2]{%
  \@ifundefined{bibfilter@cited@#1}{}{\bibitem{#1}#2}%
}
\makeatother

\begin{document}

\title {
Diamond reductions for 3-colourability of claw-free graphs}

\author[1]{Nadzieja Bartz}
\author[1]{Monika Pil\'sniak}
\author[1]{Magdalena Prorok}
\author[1,2]{Ingo Schiermeyer}
\affil[1]{\normalsize AGH University of Krakow, al. Mickiewicza 30, 30-059 Krak\'ow, Poland}
\affil[2]{\normalsize TU Bergakademie Freiberg, 09596 Freiberg, Germany}

\date{}

\maketitle
\begin{abstract}
We study reductions for $3$-colourability of claw-free graphs containing
diamonds. We describe four kinds of strips and prove that their reductions
preserve claw-freeness, $3$-colourability and the exclusion of every fixed
generalised net $N_{i,j,k}$ with positive arm lengths. Combined with a structural decomposition, these reductions either identify an explicit obstruction or produce an
equivalent diamond-free instance. More precisely: the reduced graph is claw-free;
it is $3$-colourable exactly when the original graph is; and it is
$N_{i,j,k}$-free whenever the original graph is, for every choice of
positive integers $i,j,k$.
 The reductions give polynomial-time preprocessing and transfer polynomial-time decidability
from diamond-free instances to claw-free graphs with the same net
exclusions. 
{ We apply our approach and determine the list of obstructions for the class 
of (claw,diamond,$H$)-free graphs when $H \in \{P_7, B_{0,4},  B_{1,3}, B_{2,2}, N_{1,1,1}, N_{1,1,2}, N_{1,1,3}, N_{2,2,2}\}$.}
\end{abstract}


\section{Introduction}\label{sec:intro}

The computational complexity of colouring hereditary graph classes is a
central motivation for studying forbidden induced subgraphs. For
$3$-colourability, excluding one induced graph $F$ cannot yield a
polynomial-time solvable class unless $F$ is a linear forest, that is,
a disjoint union of paths, assuming $\mathrm{P}\ne\mathrm{NP}$.
Indeed, if $F$ contains a cycle, hardness follows from
$3$-colourability of graphs of sufficiently large girth; if $F$ is a
forest with a vertex of degree at least three, it contains an induced
claw, and hardness follows already for claw-free graphs~\cite{hol,KL07}.
This motivates the study of additional forbidden induced subgraphs.
Structural and algorithmic results for forbidden pairs include those
of Randerath~\cite{Ran,Ran1} and Randerath, Schiermeyer and
Tewes~\cite{RST02}.

Induced-path restrictions form an important part of this complexity
landscape. Let $P_t$ denote the path on $t$ vertices. Ho\`ang,
Kami\'nski, Lozin, Sawada and Shu proved that, for every fixed $k$,
$k$-colourability is polynomial-time solvable on $P_5$-free
graphs~\cite{HKLSS10}. For three colours, Randerath and Schiermeyer
obtained a polynomial-time algorithm for $P_6$-free
graphs~\cite{RS04-1}, and Bruce, Ho\`ang and Sawada gave a certifying
algorithm for $P_5$-free graphs~\cite{BHS}. Bonomo, Chudnovsky,
Maceli, Schaudt, Stein and Zhong subsequently proved that even
list $3$-colourability is polynomial-time solvable on $P_7$-free
graphs~\cite{BCMSSZ18}. The number of available colours matters:
Huang proved NP-completeness of $4$-colourability for $P_7$-free
graphs and of $5$-colourability for $P_6$-free graphs~\cite{Huang16},
whereas Chudnovsky, Spirkl and Zhong proved polynomial-time
solvability of $4$-colourability for $P_6$-free graphs~\cite{CSZ19}.

For arbitrary fixed $t$, Pilipczuk, Pilipczuk and Rz\k{a}\.zewski
gave an $n^{O(\log^2 n)}$-time algorithm for $3$-colourability of
$n$-vertex $P_t$-free graphs~\cite{pil}. Thus excluding a
long induced path gives a quasipolynomial algorithm even when the
available polynomial-time results for short paths do not apply.
These results provide a natural setting for studying forbidden
pairs and for seeking structural reductions that preserve the
additional exclusion, rather than only preserving colourability.
We refer to~\cite{GJPS17,RS04,RS19} for broader surveys.

Holyer proved that deciding whether a cubic graph has a proper
$3$-edge-colouring is NP-complete~\cite{hol}. Proper edge-colourings
of a graph correspond exactly to proper vertex-colourings of its line
graph, giving a fundamental source of hardness for $3$-colourability
in claw-free graphs. Kr\'al', Kratochv\'il, Tuza and Woeginger proved
NP-completeness even for $(claw,diamond,K_4)$-free graphs~\cite{kral}.
Lozin and Purcell strengthened this to
$(claw,diamond,K_4,C_4,C_5,\ldots,C_p)$-free graphs of maximum degree
at most four, for every fixed $p\geq4$~\cite{LozPur}.
Thus diamond-freeness, even together with any fixed initial list of
forbidden induced cycles of lengths at least four, still leaves
NP-complete instances.

Large girth plays a related role in colouring complexity; see
Emden-Weinert, Hougardy and Kreuter~\cite{emden} for results combining
large girth with bounded degree. Kami\'nski and Lozin proved that
$3$-edge-colourability remains NP-hard for cubic graphs of girth at
least $g$, for every fixed $g\geq3$~\cite{KL07}. Here the girth is the
length of a shortest cycle. Taking line graphs explains the
short-cycle hardness phenomenon: a triangle-free cubic graph has a
$4$-regular $(claw,diamond,K_4)$-free line graph, and an induced cycle
of length at least four in a line graph is obtained from a cycle of the
same length in its root graph. These results motivate restrictions
involving generalised nets in addition to diamonds and short cycles.

A diamond is the graph obtained from $K_4$ by deleting an edge.
Its two nonadjacent vertices receive the same colour in every proper
$3$-colouring: the other two vertices are adjacent and use the two
remaining colours. This observation suggests identifying the
nonadjacent vertices of a diamond. To use such an operation within
a hereditary graph class, however, one must also control the induced
subgraphs created by the identification. In particular, an operation
on a claw-free graph should preserve claw-freeness and any further
induced-subgraph restrictions relevant to the problem.

We study this issue for generalised nets. A generalised net
$N_{i,j,k}$ consists of a triangle with pendant paths of positive
lengths $i,j,k$ attached at its three different vertices.
Restrictions of this form lead to structural descriptions of
$3$-colourability in diamond-free claw-free graphs~\cite{BPPS26}.
The purpose of the present paper is to give a reduction framework
that preserves these restrictions while simplifying configurations
containing diamonds.

The connection with induced paths is explicit. A generalised net
$N_{i,j,k}$ contains an induced path on
$\max\{i+j,i+k,j+k\}+2$ vertices: take two of its arms and the edge
joining their attachment vertices. In particular, both $N_{1,1,3}$
and $N_{2,2,2}$ contain an induced $P_6$. Every $(claw,P_6)$-free
graph therefore belongs to both classes in
Corollary~\ref{cor:two-tractable-net-classes}. These containments are
strict, since every path is claw-free and avoids every generalised
net. Thus our polynomial-time consequences apply to claw-free classes
with arbitrarily long induced paths. Within the claw-free setting,
the net exclusions extend the known $P_6$-free case~\cite{Ran,RS04-1}
by controlling how three paths attach to a triangle. Our reduction
argument preserves these net exclusions and transfers the
corresponding diamond-free algorithms to the larger claw-free classes.

The removable-set and strip approach originates in work of Macekov\'a
and Maffray, presented in~\cite{MM19}. We give complete proofs in the
form needed here and establish simultaneous preservation of generalised-net
exclusions.

Our approach uses removable sets and strips (defined in Section~\ref{sec:strips}). A removable set can be
deleted because every $3$-colouring of the remaining graph extends
across it. More generally, the internal triangles of a strip impose
a specified relation on the colours of its ends. We replace the
strip by a smaller graph that expresses this relation. We consider
linear, square, semi-square and triple strips. A closed strip
whose end-edge conflicts with its forced end-colours is treated
directly as an obstruction to $3$-colourability.

The main reduction lemma, Lemma~\ref{lem:strip-reduction}, proves
three properties simultaneously:

\noindent $(1)$ the reduced graph $G'$ is (claw,diamond)-free;

\noindent $(2)$ a graph $G'$ is $3$-colourable exactly when the original graph $G$ is;
   
\noindent $(3)$ and $G'$ is $N_{i,j,k}$-free whenever the original graph is, for every choice of positive integer~$i,j,k$.

The structural
Lemma~\ref{lem:strip-structure-revised} identifies strips in connected
(claw, $K_4$, $W_5$)-free graphs of minimum degree at least three that
contain a diamond, apart from explicitly described exceptional
graphs. Both $K_4$ and $W_5$ are excluded since they are not
$3$-colourable. The proof of the reduction lemma explicitly describes how to extend a colouring of the
reduced graph.

Iterating the reductions gives our main Theorem~\ref{thm:diamond-elimination}:

\medskip
{\it An input either yields a terminal obstruction or is transformed into an
equivalent diamond-free graph, with all the stated generalised-net
restrictions preserved.}
\medskip

Beineke's characterisation of line graphs by nine forbidden induced
subgraphs~\cite{Beineke70} provides the structural bridge to
edge-colouring. In the form used here, a $(claw,diamond,K_4)$-free
graph is the line graph of a subcubic triangle-free graph, as recorded
by Munaro~\cite{linegraphs}. Its vertex-colourings correspond to
edge-colourings of that root graph. Section~\ref{sec:linegraphs}
recalls this characterisation and gives a direct construction of the
root. It connects the colour constraints imposed by diamonds with
structural questions about edge-colouring subcubic graphs, including
the occurrence of overfull graphs and snarks.

Our reductions give polynomial-time preprocessing, as proved in
Proposition~\ref{prop:polynomial-diamond-elimination}. For every fixed
positive triple $(i,j,k)$, we show that $3$-colourability on
$(claw,N_{i,j,k})$-free graphs is polynomial-time solvable exactly
when it is polynomial-time solvable on the subclass that also forbids
diamonds and $K_4$. Equivalently, it suffices to
solve $3$-edge-colourability on triangle-free subcubic graphs with no
ordinary $S_{i+1,j+1,k+1}$ subgraph. In particular, the diamond-free
results recalled from~\cite{BPPS26} yield polynomial-time decision
algorithms for $(claw,N_{1,1,3})$-free and $(claw,N_{2,2,2})$-free
graphs. Section~\ref{sec:algorithmic-consequences} proves these
consequences and explains how constructive algorithms and certificates
can be transferred. The general diamond-free class remains
NP-complete; the contribution is to preserve the extra net exclusions
that make a subclass tractable.

The paper is organised as follows. Section~\ref{sec:preliminary} introduces the notation and
basic preprocessing steps for $3$-colourability. Section~\ref{sec:linegraphs} recalls the
connection with line graphs and edge-colouring, records the corresponding
edge-colouring reductions, and defines the exceptional graph families.
Section~\ref{sec:quoted-classifications} presents known structural classifications and derives their
consequences for diamond-free graphs. 
Section~\ref{sec:removable} gives a criterion for removable
sets with at most two boundary vertices. Section~\ref{sec:strips} proves the
structural and strip-reduction lemmas and the theorem reducing claw-free
graphs to diamond-free instances.
Finally, Section~\ref{sec:algorithmic-consequences}  establishes the algorithmic
implications of our reductions. 

\section{Preliminaries}\label{sec:preliminary}

All graphs are finite, simple and undirected. We use the terminology
of Bondy and Murty~\cite{BM08}. For $X\subseteq V(G)$, the induced
subgraph of $G$ on $X$ is denoted by $G[X]$, and $G-X$ denotes
$G[V(G)\setminus X]$. For a vertex $v$, its open and closed
neighbourhoods are $N_G(v)$ and $N_G[v]=N_G(v)\cup\{v\}$.
We omit the subscript when the graph is clear. We write
$d_G(v)=|N_G(v)|$, and denote the minimum and maximum degree of $G$
by $\delta(G)$ and $\Delta(G)$. A graph is \emph{subcubic} if its
maximum degree is at most three. We write $\alpha(G)$ for the independence
number of $G$, that is, the maximum size of a set of pairwise
nonadjacent vertices.

A proper $k$-colouring of $G$ is a map
$c:V(G)\longrightarrow\{1,\ldots,k\}$ such that $c(u)\ne c(v)$
whenever $uv\in E(G)$. The least such $k$ is the chromatic number
$\chi(G)$. A proper edge-colouring assigns different colours to
incident edges; its minimum number of colours is the chromatic
index $\chi'(G)$. For a family $\mathcal H$ of graphs, we say that
$G$ is \emph{$\mathcal H$-free} if no induced subgraph of $G$ is
isomorphic to a member of $\mathcal H$. Whenever an ordinary
subgraph is intended, we state explicitly that it need not be
induced.

The \emph{claw} is the graph $K_{1,3}$. The \emph{diamond} is the graph $K_4-e$, and
its two nonadjacent vertices are called its ends.
The \emph{generalised net} $N_{i,j,k}$, for positive integers
$i,j,k$, is obtained from a triangle by attaching paths of lengths
$i,j,k$ at its three different vertices; these paths have no further
vertices or edges in common. In particular, $N_{1,1,1}$ is the
\emph{net}.
We call $N_{i,j,0}$ the \emph{generalised bull} $B_{i,j}$.
We write $S_{i,j,k}$ for the tree obtained by identifying
one endpoint of each of three otherwise vertex-disjoint paths of
lengths $i,j,k$. A \emph{wheel} $W_5$ consists of a $5$-cycle and
one further vertex adjacent to every vertex of that cycle.
For $p\geq1$, define the \emph{spindle graph} $M_{3p+1}$ on
$u_0,\ldots,u_{3p}$ as follows. For each $1\leq r\leq p$, put a diamond
on $\{u_{3r-3},u_{3r-2},u_{3r-1},u_{3r}\}$ whose nonadjacent ends are
$u_{3r-3},u_{3r}$, and finally add $u_0u_{3p}$. No further edges are
present. Equivalently,
\[
 E(M_{3p+1})=\{u_0u_{3p}\}\cup
 \bigcup_{r=1}^{p}\left(
 \binom{\{u_{3r-3},u_{3r-2},u_{3r-1},u_{3r}\}}{2}
 \setminus\{\{u_{3r-3},u_{3r}\}\}\right).
\]

Observe that $M_4 \cong K_4$ and $M_7$ is known as the Moser spindle.

\begin{figure}[htb]
    \centering {   \includegraphics[width=0.4\linewidth]{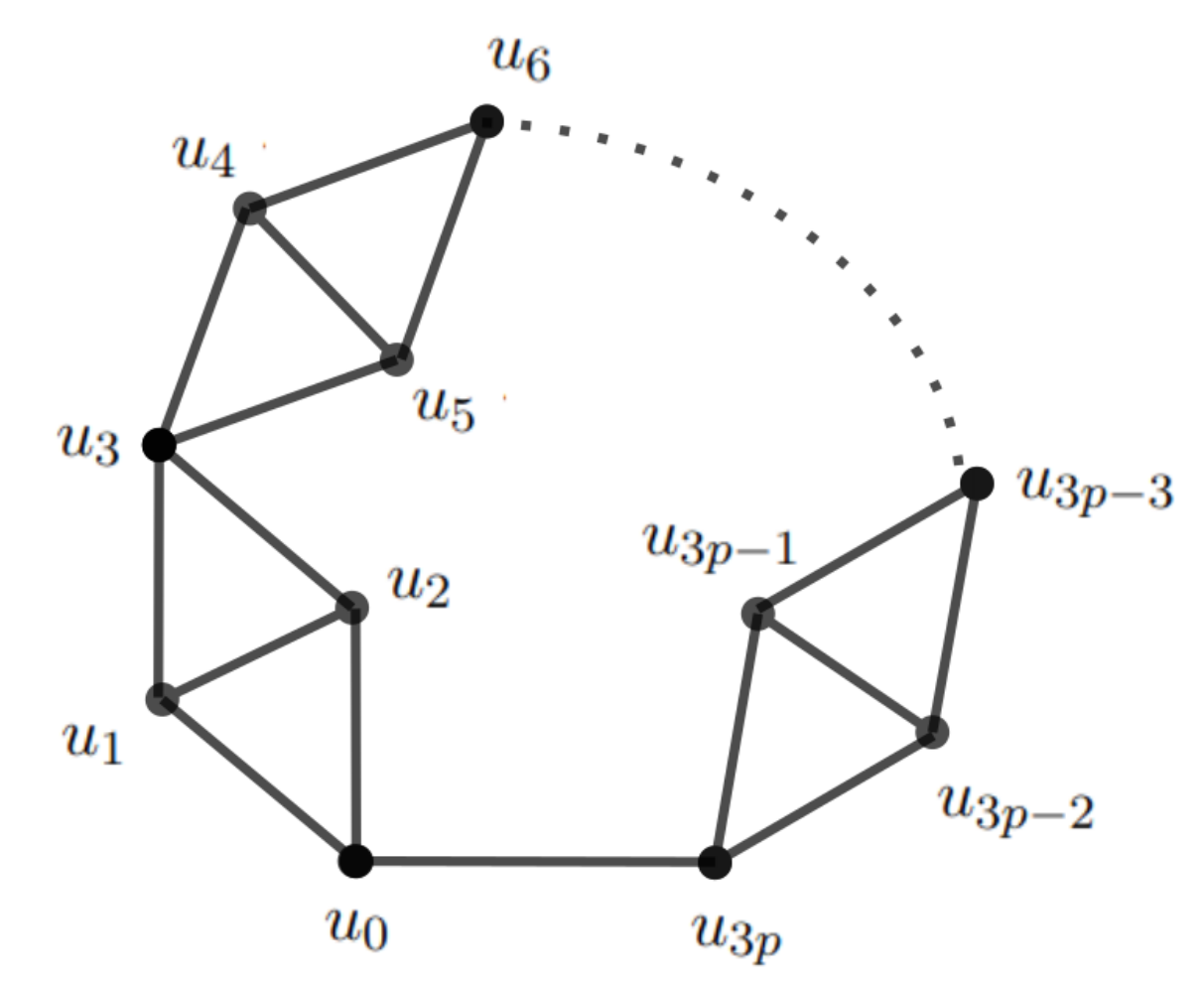}}
    \caption{The spindle graph $M_{3p+1}$.}
    \label{spindler}
\end{figure}

We first record the elementary preprocessing steps for
$3$-colourability. A vertex of degree at most two can be deleted:
any $3$-colouring of the remaining graph extends by choosing a
colour absent from its neighbourhood. Disconnected graphs can be
treated componentwise. If $v$ is a cut-vertex and $C_1,\ldots,C_t$
are the components of $G-v$, then $G$ is $3$-colourable if and only
if each $G[V(C_r)\cup\{v\}]$ is $3$-colourable. Indeed, the colours
can be permuted independently in these subgraphs so that they
agree at $v$. Each of these operations passes to induced subgraphs
and hence preserves every forbidden induced-subgraph condition.

A graph containing $K_4$ is not $3$-colourable. Conversely, a
$K_4$-free graph of maximum degree at most three is $3$-colourable
by Brooks' theorem, applied to its connected components. 
Since $W_5$ is not $3$-colourable, any graph containing
an induced $W_5$ is also a negative instance.
After repeatedly applying the above reductions, it suffices
to consider connected $(claw,K_4,W_5)$-free graphs of minimum degree at
least three. The following elementary bound explains the role of
wheels in this setting.

\begin{Lemma}\label{lem:degree-five-wheel}
Let $G$ be a $(claw,K_4)$-free graph. Then $\Delta(G)\leq5$.
If $d_G(v)=5$, then $G[N_G[v]]\cong W_5$.
Consequently, every $(claw,K_4,W_5)$-free graph has maximum degree
at most four.
\end{Lemma}
\begin{proof}
Put $J=G[N_G(v)]$. The absence of $K_4$ makes $J$ triangle-free,
and the absence of a claw gives $\alpha(J)\leq2$.
The neighbours of a vertex of $J$ form an independent set, so
every vertex of $J$ has at most two neighbours. Its nonneighbours
form a clique: two nonadjacent nonneighbours, together with the
vertex itself, would be an independent set of size three.
Since $J$ is triangle-free, there are at most two such
nonneighbours. Hence $|V(J)|\leq5$.
If $|V(J)|=5$, both bounds force every vertex of $J$ to have degree
two. The only triangle-free $2$-regular graph on five vertices is
$C_5$, proving the assertion.
\end{proof}

The hypotheses used to locate a strip and those used to reduce it
are kept distinct. The structural lemma concerns the preprocessed
graphs described above. The reduction lemma itself assumes
claw-freeness and the specified strip, and therefore applies even
when a reduction has changed the degrees or the block structure.

\section{Line graphs and exceptional families}\label{sec:linegraphs}
\subsection{Line graphs and edge-colouring}
The \emph{line graph} $L(H)$ has vertex set $E(H)$, with two vertices
adjacent precisely when their corresponding edges share an endpoint.
Consequently,
\[
 \chi(L(H))=\chi'(H).
\]
Beineke's characterisation~\cite{Beineke70} describes line graphs by
nine forbidden induced subgraphs. One of them is the claw, and each
of the other eight contains an induced diamond. Hence every
$(claw,diamond)$-free graph is a line graph. In fact, its root graph
can be chosen triangle-free; forbidding $K_4$ then makes the root graph
subcubic. We use the following precise form, recorded by  Kaminski and Lozin \cite{KL07-1} and
Munaro~\cite{linegraphs}.

\begin{theorem}[Kaminski and Lozin \cite{KL07-1}, Munaro~\cite{linegraphs}]\label{thm:linegraphs}
A graph is $(K_4,claw,diamond)$-free if and only if it is the line graph
of a subcubic triangle-free graph.
\end{theorem}

The construction in the proof is polynomial-time for a
$(K_4,claw,diamond)$-free input: enumerate its triangles and its edges
not lying in a triangle to obtain all nonsingleton maximal cliques,
and handle isolated vertices separately. It produces a root graph $H$ with
$|E(H)|=|V(G)|$ and at most $2|V(G)|$ vertices.

This correspondence also explains the relevance of snarks: a connected,
bridgeless cubic graph of girth at least five and chromatic index four
is called a snark. A snark is a negative instance of $3$-edge-colourability, and its line graph is
a negative instance of $3$-colourability in our diamond-free class.
The hardness results of Holyer~\cite{hol} and Kami\'nski and
Lozin~\cite{KL07} show why the passage to a root graph requires
additional structural restrictions to yield a polynomial-time algorithm.

If we forbid additionally an induced $N_{i,j,k}$, where $i,j,k\geq1$, then Theorem~\ref{thm:linegraphs} leads to Lemma~\ref{lem:net-transfer}.

\begin{Lemma}\label{lem:net-transfer}
Let $H$ be a triangle-free graph, and let $i,j,k\geq 1$.
Then $L(H)$ contains an induced $N_{i,j,k}$ if and only if $H$ contains
a not necessarily induced subgraph isomorphic to $S_{i+1,j+1,k+1}$.
Equivalently, $L(H)$ is $N_{i,j,k}$-free if and only if $H$ contains
no such ordinary subgraph.
\end{Lemma}

\begin{remark}\label{rem:induced-star-warning}
The forbidden subgraph on the $H$ side of Lemma~\ref{lem:net-transfer}
is not required to be induced. For example, the Petersen graph has
ten vertices and fifteen edges, so it contains no induced $S_{3,3,3}$,
which has ten vertices and nine edges. Nevertheless, it contains an
ordinary $S_{3,3,3}$. Thus an assumption that $H$ is merely induced-
$S_{3,3,3}$-free cannot be substituted for the assumption in that lemma.
\end{remark}

Applying Lemma~\ref{lem:net-transfer} to $N_{2,2,2}$ we have shown the following result in~\cite{BPPS26}.

\begin{Lemma}\label{lem:edge-reductions}
Let $H$ be a simple graph with $\Delta(H)\leq 3$.
The following reductions preserve $3$-edge-colourability.
\begin{enumerate}
\item If $d_H(v)\leq 1$, delete $v$.
\item If $uv\in E(H)$ and $d_H(u)=d_H(v)=2$, delete $u$ and $v$.
\item If $w_1w_2w_3w_4w_1$ is an induced cycle and
$d_H(w_1)=d_H(w_3)=2$, delete all four vertices of the cycle.
\item If $e=uv$ is a bridge, solve the problem separately on the two
components $H_u,H_v$ of $H-e$ containing $u$ and $v$, respectively;
$H$ is $3$-edge-colourable if and only if both
$H_u$ and $H_v$ and all other connected components are.
\end{enumerate}
In each case a colouring of the reduced graph or graphs can be
extended to a colouring of $H$ in polynomial time.
\end{Lemma}

\subsection{Exceptional families}\label{sec:exceptional-families}
A graph $H$ is \emph{overfull} if
\[
 |E(H)|>\Delta(H)\lfloor |V(H)|/2\rfloor.
\]
Each colour class in an edge-colouring is a matching of size at most
$\lfloor |V(H)|/2\rfloor$. Hence an overfull graph of maximum degree three is not
$3$-edge-colourable.

\begin{figure}[htbp]
\centering
\begin{subfigure}[b]{.36\linewidth}
\centering
\includegraphics[width=\linewidth]{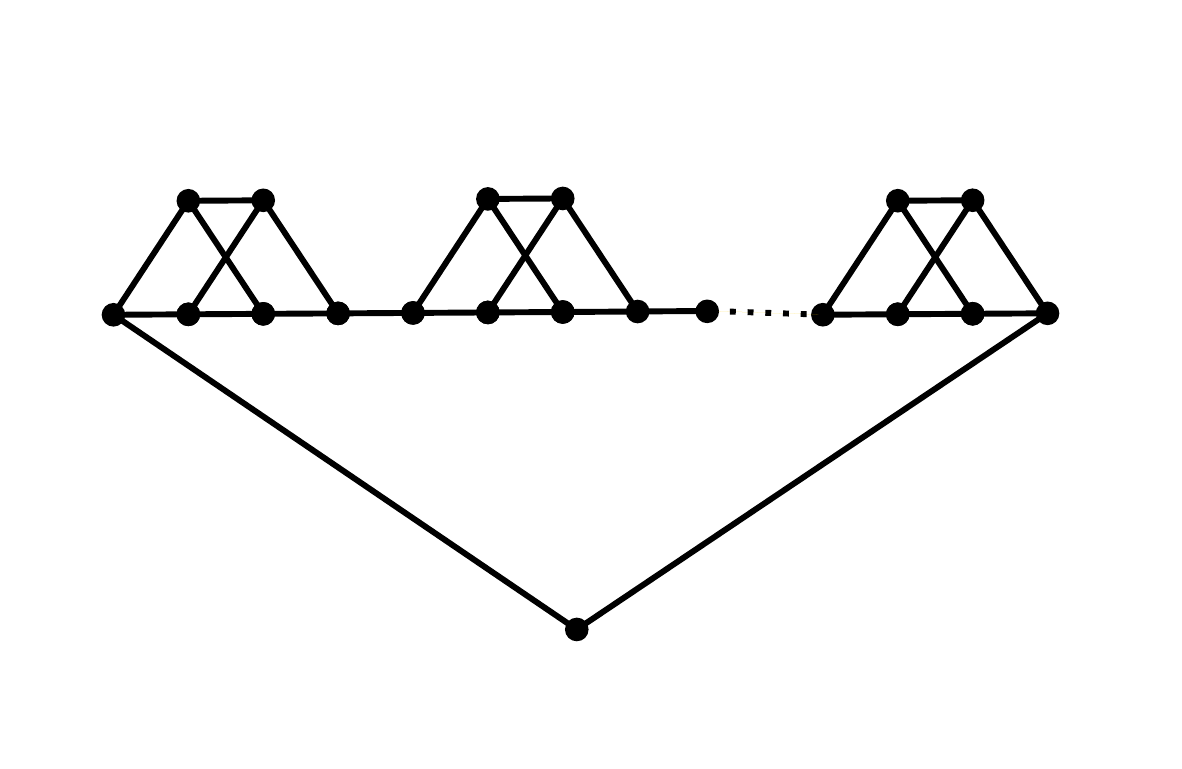}
\caption{$D_{6i+1}$.}\label{pic:thm::N222-pic1}
\end{subfigure}\hfill
\begin{subfigure}[b]{.36\linewidth}
\centering
\includegraphics[width=\linewidth]{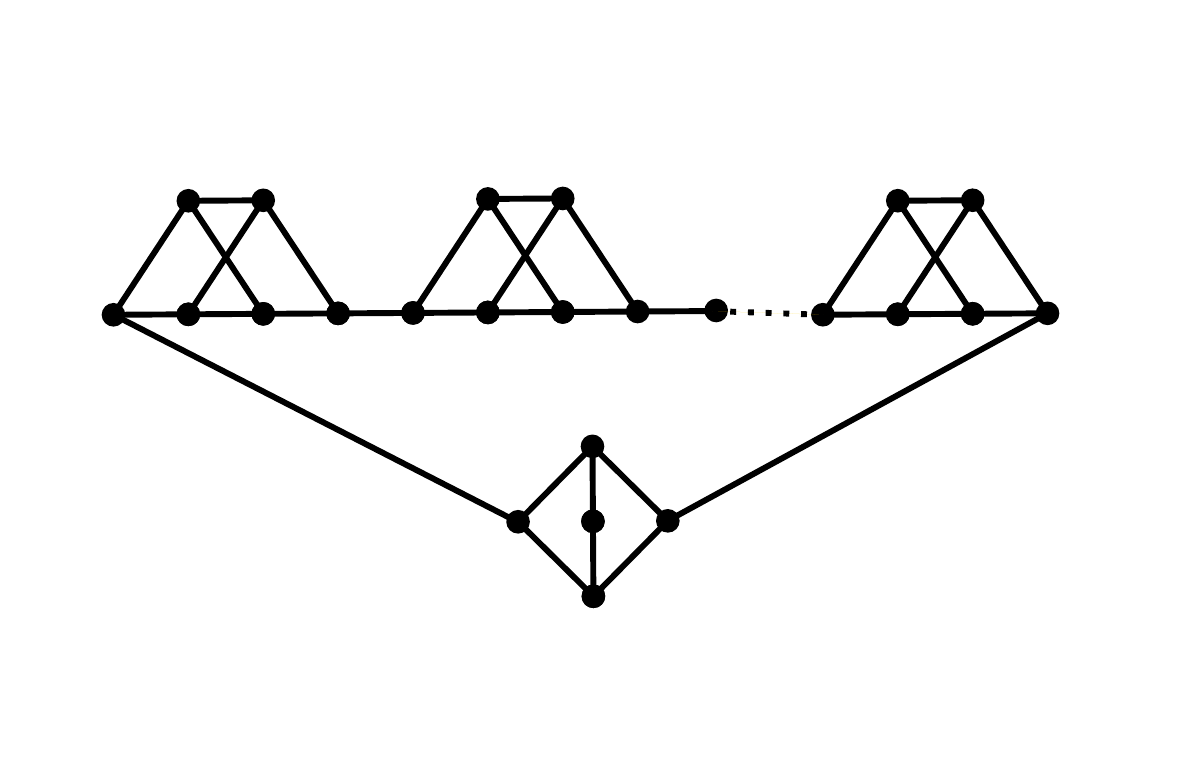}
\caption{$D_{6i+5}$.}\label{pic:thm::N222-pic2}
\end{subfigure}

\medskip
\begin{subfigure}[b]{.36\linewidth}
\centering
\includegraphics[width=\linewidth]{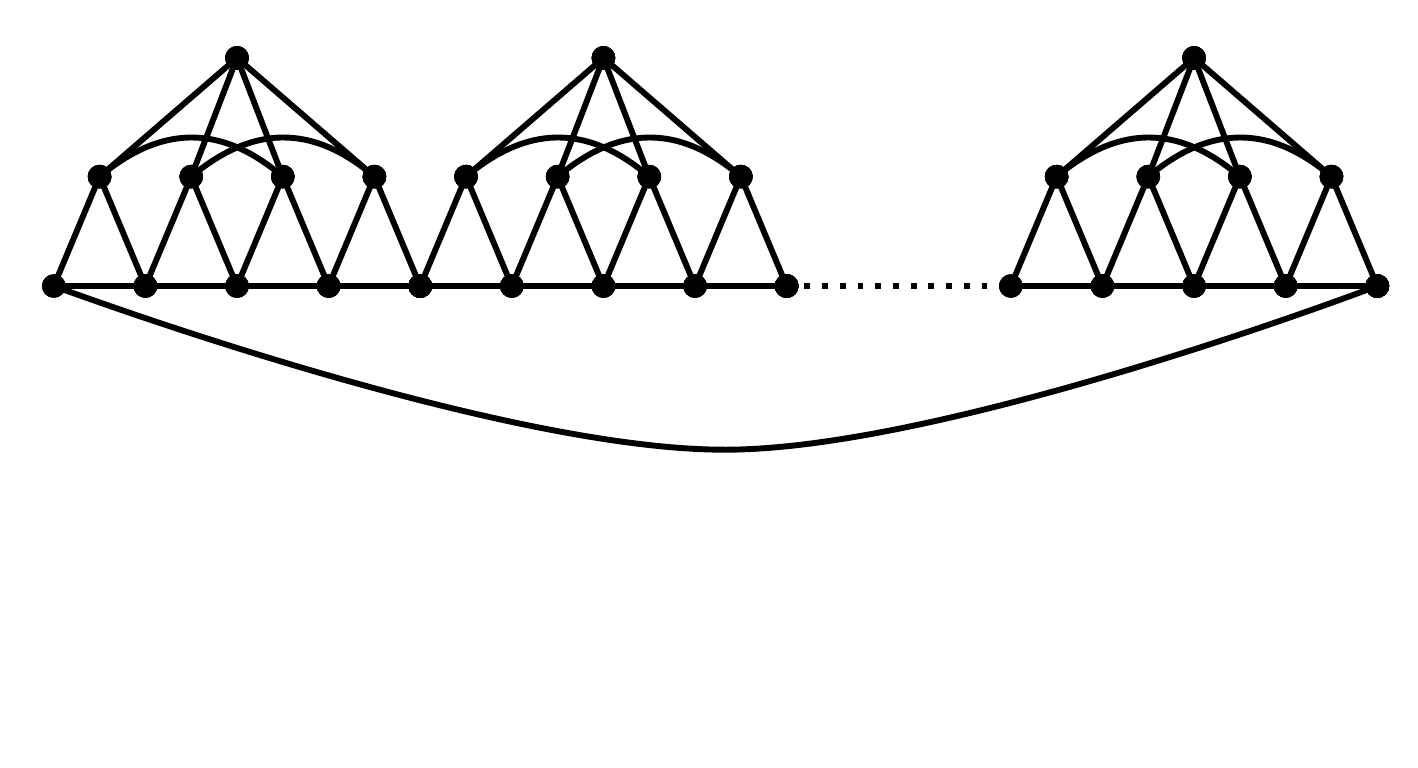}
\caption{$B_{9i+1}=L(D_{6i+1})$.}\label{pic:L(B_1)}
\end{subfigure}\hfill
\begin{subfigure}[b]{.36\linewidth}
\centering
\includegraphics[width=\linewidth]{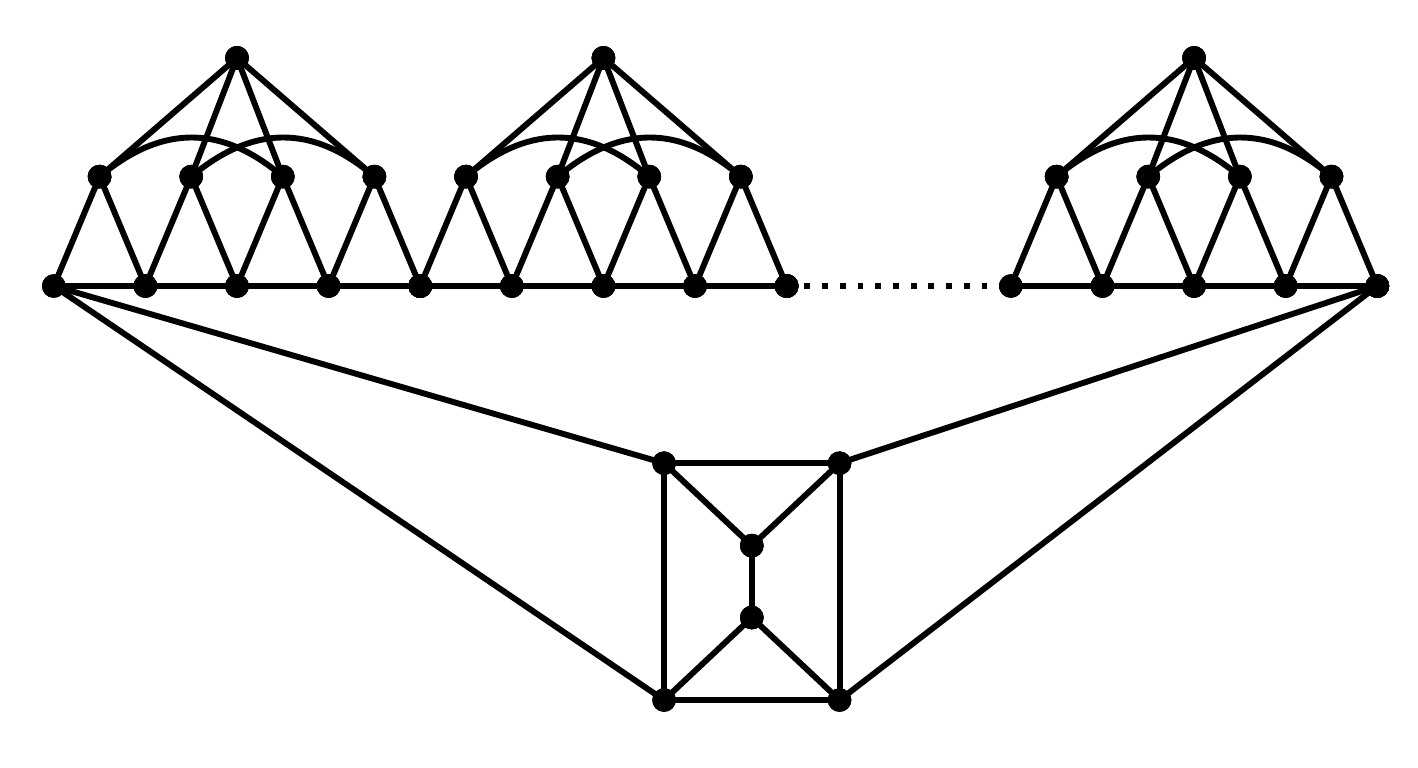}
\caption{$B_{9i+7}=L(D_{6i+5})$.}\label{pic:L(B7)}
\end{subfigure}
\caption{The exceptional families $B_{9i+1}$ and $B_{9i+7}$ and their
root graphs $D_{6i+1}$ and $D_{6i+5}$, respectively, from~\cite{BPPS26}.
Dots indicate repetitions of the displayed blocks.}
\label{fig:exceptional-families}
\end{figure}

For completeness, we specify the exceptional families used below;
these are the families from~\cite{BPPS26}, illustrated in
Figure~\ref{fig:exceptional-families}.
Let $T=K_{3,3}-ab$, where $a,b$ are the two degree-two vertices.
Take $i\geq1$ disjoint copies $T_1,\ldots,T_i$, with corresponding
ends $a_r,b_r$.


\begin{itemize}
\item To obtain $D_{6i+1}$, add the connectors $b_ra_{r+1}$ cyclically,
where $a_{i+1}=a_1$, and subdivide $b_i a_1$ once.
\item To obtain $D_{6i+5}$, add $b_ra_{r+1}$ for $1\leq r<i$.
Take a disjoint $K_{2,3}$, choose two of its three degree-two vertices
$u,v$, and add $b_i u$ and $v a_1$.
\end{itemize}
Define
\[
 B_{9i+1}=L(D_{6i+1}),\qquad B_{9i+7}=L(D_{6i+5}).
\]
Both root graphs have exactly one degree-two vertex and all other
vertices have degree three. Their orders are odd and they are overfull,
so none of the corresponding line graphs is $3$-colourable. In
particular, $D_7$ is $K_{3,3}$ with one edge subdivided once.
We write $P^*$ for the Petersen graph with one vertex deleted.

\section{Quoted classifications}\label{sec:quoted-classifications}

The families $D$ and $B$ appearing in these
statements are shown in Figure~\ref{fig:exceptional-families}. The word ``contains'' in their conclusions
allows a subgraph that need not be induced. In the root graph statements
we explicitly forbid an ordinary subdivided claw, as required by
Lemma~\ref{lem:net-transfer}. These results describe the instances that
remain after the diamond reductions.

\subsection{Excluding $P_{k}$.}
\begin{theorem}[{\cite[Theorem 3]{HS25}}]\label{thm:clawP7}
	Let $G$ be a connected, $(claw, P_7)$-free graph. Then
	\begin{enumerate}
		\item $G$ contains an induced $W_5$ or
		\item $G$ contains a (not necessarily induced) spindle graph $M_{3i+1}$ for some $i\in \{1,2,3\}$ or
        \item $G$ contains a (not necessarily induced) graph from $\{E_1, \ldots, E_7\}$ or
		\item $G$ is $3$-colourable. 
	\end{enumerate}
\end{theorem}

The graph $E_2$ is isomorphic to the graph $B_{10}$ and the other six graphs contain a diamond.
All of the graphs $\{E_1, \ldots, E_7\}$ and $M_{10}$ are not 3-colourable and contain an induced $P_6$. For $(claw,P_6)$-free graphs, the authors obtained
the following stronger result.

\begin{theorem}[{\cite[Theorem 4]{HS25}}]\label{thm:clawP6}
	Let $G$ be a connected, $(claw, P_6)$-free graph. Then
	\begin{enumerate}
		\item $G$ contains an induced $W_5$ or
		\item $G$ contains a (not necessarily induced) spindle graph $M_{3i+1}$ for some $i\in \{1,2\}$ or
		\item $G$ is $3$-colourable. 
	\end{enumerate}
\end{theorem}

The following are the corollaries for diamond-free graphs.

\begin{corollary}\label{thm:clawdiamP7}
    Let $G$ be a connected, $(K_4,claw, diamond, P_7)$-free graph. Then $G$ contains a (not necessarily induced) graph $B_{10}$ or $G$ is $3$-colourable.
\end{corollary}

\begin{corollary}\label{thm:clawdiamP6}
    Let $G$ be a connected, $(K_4, claw, diamond, P_6)$-free graph. Then $G$ is $3$-colourable.
\end{corollary}

\subsection{Excluding $B_{i,j}$.}

\begin{theorem}[{\cite[Theorem 3]{HPS25}}]\label{thm:clawbull}
	Let $G$ be a connected, $(claw, B_{i,j})$-free graph, where $i+j=4$. Then $G$ is $3$-colourable or one of the following possibilities occurs:
	\begin{enumerate}
		\item $G$ contains an induced $W_5$ or
		\item $G$ contains a (not necessarily induced) spindle graph $M_{3i+1}$ for some $i\geq1$ or
        \item $G$ contains a (not necessarily induced) graph from $\{F_1, \ldots, F_4\}$. 
	\end{enumerate}
\end{theorem}

The graph $F_4$ is isomorphic to the graph $B_{10}$ and the other three graphs contain a diamond.

\begin{corollary}\label{thm:clawdiambull}
    Let $G$ be a connected, $(K_4, claw, diamond, B_{i,j})$-free graph, where $i+j=4$. Then $G$ contains a (not necessarily induced) graph $B_{10}$ or $G$ is $3$-colourable.
\end{corollary}

\subsection{Excluding $N_{i,j,k}$.}

\begin{theorem}[{\cite[Theorem~7]{BPPS26}}]\label{thm::N113}
	Let $G$ be a connected, $(claw, diamond)$-free graph. {If $G$ is
    $N_{1,1,2}$-free or $N_{1,1,3}$-free,} then $G$ contains $K_4$ or $B_{10}$ or $G$ is $3$-colourable. 
\end{theorem}

\begin{corollary}\label{cor:N111}
	Let $G$ be a connected, $(claw, diamond, N_{1,1,1})$-free graph. Then $G$ contains $K_4$ or $G$ is $3$-colourable.
\end{corollary}

\begin{theorem}[{\cite[Theorem~8]{BPPS26}}]\label{thm::N222}
    Let $G$ be a connected, $(claw, diamond, N_{2, 2, 2}, C_5)$-free graph. Then for some $i \geq 1$ the graph
    $G$ contains $B_{9i +1}$ or $B_{9i +7}$ or $K_4$ or $G$ is $3$-colourable. 
\end{theorem}

In fact, Theorem~\ref{thm::N222} has been obtained from Theorem~\ref{thm::N222lin} applying Lemma~\ref{lem:net-transfer}.

\begin{theorem}[{\cite[Theorem~9]{BPPS26}}]\label{thm::N222lin}
    Let $H$ be a connected, subcubic triangle-free graph, irreducible under the operations of Lemma~\ref{lem:edge-reductions}. If $H$ contains no (not necessarily induced) subgraph isomorphic to $S_{3,3,3}$ and no induced $C_5$, then
     \begin{enumerate}
        \item $H$ is isomorphic to $D_{6i +1}$ for some $i \geq 1$ or
        \item $H$ is isomorphic to $D_{6i +5}$ for some $i \geq 1$ or
        \item $H$ is $3$-edge-colourable. 
    \end{enumerate}
\end{theorem}

\begin{theorem}[{\cite[Theorem~12]{BPPS26}}]\label{thm::N222C5}
      Let $G$ be a connected, $(claw, diamond, N_{2, 2, 2})$-free graph. If $G$ contains an induced $C_5$, then 
      \begin{enumerate}
      \item
      $G$ contains $K_4$ or $B_{10}$ or $L(P^*)$ or 
      \item $G$ contains a line graph of an overfull graph $H$ consisting of an odd cycle $C_9$ with $4$ chords or 
      \item $G$ is $3$-colourable.
      \end{enumerate}
\end{theorem}

In fact, Theorem~\ref{thm::N222C5} has been obtained from Theorem~\ref{thm::N222C5lin} applying Lemma~\ref{lem:net-transfer}.

\begin{theorem}[{\cite[Theorem~13]{BPPS26}}]\label{thm::N222C5lin}
      Let $H$ be a connected, triangle-free subcubic graph, irreducible under the operations of Lemma~\ref{lem:edge-reductions}. If $H$ contains no (not necessarily induced) subgraph isomorphic to $S_{3,3,3}$ and $H$ contains an induced $C_5$, then
    \begin{enumerate}
        \item $H$ is isomorphic to $D_7$ or $P^*$ or
        \item $H$ is an overfull graph consisting of an odd cycle $C_9$ with $4$ chords or
        \item $H$ is $3$-edge-colourable.        
    \end{enumerate}
\end{theorem}

\section{Removable sets}\label{sec:removable}
We use the removable-set concept from~\cite{MM19}. The following
criterion makes the extension argument explicit for two boundary vertices.

For $R\subseteq V(G)$, the \emph{border} of $R$ is
\[
  \partial_G R=\{v\in R:N_G(v)\setminus R\ne\emptyset\}.
\]
A nonempty proper subset $R$ of $V(G)$ is \emph{removable} if every proper
$3$-colouring of $G-R$ extends to a proper $3$-colouring of $G$.
Consequently, $G$ is $3$-colourable if and only if $G-R$ is
$3$-colourable. For example, a singleton containing a vertex of degree at
most two is removable.

\begin{Lemma}\label{lem:removable-two-ends}
Let $R$ be a nonempty proper subset of $V(G)$, and let $x,y\in R$ be
distinct vertices such that $\partial_G R\subseteq\{x,y\}$ and
\[
 |N_G(x)\setminus R|\leq 2,
 \qquad |N_G(y)\setminus R|\leq 2.
\]
Suppose that at least one of the following conditions holds:
\begin{enumerate}[label=(\alph*)]
\item $G[R]$ has a proper $3$-colouring in which $x$ and $y$ have the
same colour and a proper $3$-colouring in which they have different colours;
\item $G[R]$ is $3$-colourable and each of $x,y$ has at most one
neighbour outside $R$;
\item $G[R]$ has a proper $3$-colouring in which $x$ and $y$ have
different colours, and at least one of $x,y$ has at most one neighbour
outside $R$.
\end{enumerate}
Then $R$ is removable.
\end{Lemma}

\begin{proof}
Fix any proper $3$-colouring $f:V(G)\setminus R\to\{1,2,3\}$, and put
\[
 X=\{1,2,3\}\setminus f(N_G(x)\setminus R),
 \qquad
 Y=\{1,2,3\}\setminus f(N_G(y)\setminus R).
\]
Both sets are nonempty. Since only $x$ and $y$ can have neighbours
outside $R$, it suffices to find a proper $3$-colouring $g$ of $G[R]$
with $g(x)\in X$ and $g(y)\in Y$.

For any given $3$-colouring of $G[R]$, a permutation of the colours can
assign any prescribed common colour to $x,y$ when their colours agree,
and any prescribed ordered pair of distinct colours when their colours
differ.

In case (a), choose arbitrary $c_x\in X$ and $c_y\in Y$. Use a colouring
in which $x,y$ have the same colour if $c_x=c_y$, and one in which their
colours differ otherwise. A permutation of the colours then gives
$g(x)=c_x$ and $g(y)=c_y$.

In case (b), $|X|,|Y|\geq 2$. Thus $X\cap Y\ne\emptyset$, and there
also exist $c_x\in X$, $c_y\in Y$ with $c_x\ne c_y$. Start with any
proper $3$-colouring of $G[R]$. If $x,y$ have the same colour, map that
colour to a member of $X\cap Y$; otherwise, map their colours to
$c_x,c_y$.

In case (c), we may assume that $x$ has at most one neighbour outside
$R$, so $|X|\geq 2$. Choose $c_y\in Y$ and
$c_x\in X\setminus\{c_y\}$. A proper $3$-colouring of $G[R]$ in which
$x,y$ have different colours can be permuted to give $g(x)=c_x$ and
$g(y)=c_y$.

In every case, $f$ and $g$ together form a proper $3$-colouring of $G$.
\end{proof}

When the required colourings of $G[R]$ are supplied, this proof also gives
an explicit extension procedure. A polynomial-time reduction based on
this lemma must additionally specify how $R$ and these colourings are
found.

\section{Strips and tyres}\label{sec:strips}
We use the terminology of strips and tyres from~\cite{MM19}.
Our definitions permit an end-edge in linear and square strips; a
closed strip whose end-edge contradicts its forced end-colours is
treated separately. 

A \emph{tyre} is the square $C_t^2$ of a cycle of length $t\geq6$:
its vertices $v_0,\ldots,v_{t-1}$ are adjacent when their cyclic distance
is one or two. A \emph{pseudo-tyre} is $C_t^2-v_1v_{t-1}$.

We use the following induced subgraphs $S$ of $G$.
\begin{itemize}
\item A \emph{linear strip} has vertices $s_0,\ldots,s_t$, $t\geq3$,
and edge-set
\[
 \{s_is_{i+1}:0\leq i<t\}\cup
 \{s_is_{i+2}:0\leq i<t-1\},
\]
possibly together with $s_0s_t$. Only $s_0,s_t$ may have neighbours
outside $S$.
\item A \emph{square strip} has vertices $s_0,\ldots,s_6$ and edge-set
\begin{align*}
E(S)=\{&s_0s_1,s_0s_2,s_1s_2,s_4s_5,s_4s_6,s_5s_6,\\
       &s_1s_5,s_2s_4,s_3s_1,s_3s_2,s_3s_4,s_3s_5\},
\end{align*}
possibly together with $s_0s_6$. Only $s_0,s_6$ may have neighbours
outside $S$.
\item A \emph{semi-square strip} has vertices $s_0,\ldots,s_5$ and
edge-set
\begin{align*}
E(S)=\{&s_0s_1,s_0s_2,s_1s_2,s_4s_5,s_1s_4,s_2s_5,\\
       &s_3s_1,s_3s_2,s_3s_4,s_3s_5\}.
\end{align*}
Only $s_0$ may have neighbours outside $S$.
\item A \emph{triple strip} has vertices $s_1,\ldots,s_6$ and edge-set
\[
 \{s_is_{i+1}:1\leq i\leq5\}\cup\{s_6s_1,s_2s_4,s_2s_6,s_4s_6\}.
\]
Only $s_1,s_3,s_5$ may have neighbours outside $S$.
\end{itemize}
The vertices permitted to have outside neighbours are the \emph{ends}
of the strip; all its other vertices are \emph{internal}.
A linear or square strip with its optional end-edge present is called
\emph{closed}.

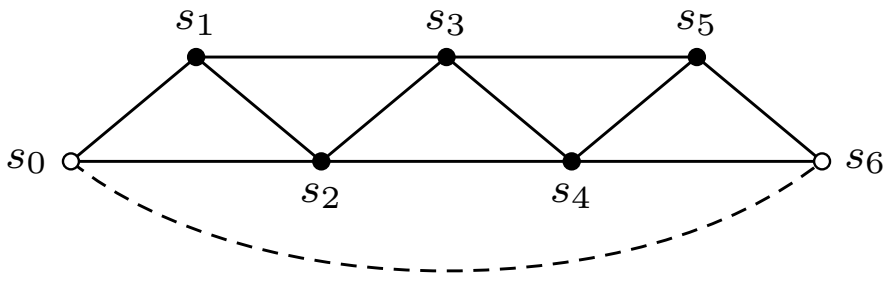
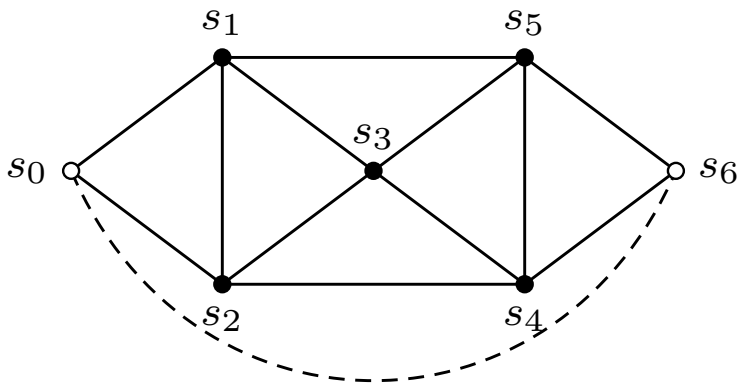
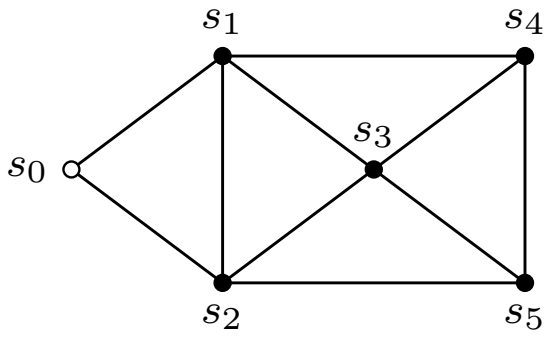
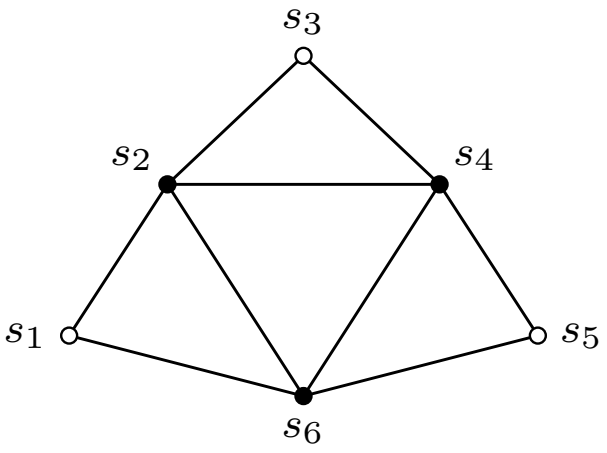
\begin{figure}[!t]
\centering
\begingroup
\tikzset{
  strip edge/.style={line width=.55pt},
  strip inner/.style={circle,draw=black,fill=black,minimum size=3pt,
    inner sep=0pt,outer sep=0pt,line width=.45pt},
  strip end/.style={strip inner,fill=white},
  strip label/.style={font=\scriptsize,inner sep=1pt},
  strip optional/.style={strip edge,dash pattern=on 3pt off 2pt}
}
\begin{subfigure}[t]{.47\linewidth}
\centering
\begin{tikzpicture}[x=.92cm,y=.92cm]
  \foreach \i/\x/\y in {0/0/0,1/.9/.75,2/1.8/0,3/2.7/.75,4/3.6/0,5/4.5/.75,6/5.4/0}
    \coordinate (l\i) at (\x,\y);
  \foreach \i/\j in {0/1,1/2,2/3,3/4,4/5,5/6,0/2,1/3,2/4,3/5,4/6}
    \draw[strip edge] (l\i)--(l\j);
  \draw[strip optional] (l0) .. controls (1.3,-1.05) and (4.1,-1.05) .. (l6);
  \foreach \i in {1,2,3,4,5} \node[strip inner] at (l\i) {};
  \foreach \i in {0,6} \node[strip end] at (l\i) {};
  \foreach \i in {1,3,5} \node[strip label,above=3pt] at (l\i) {$s_{\i}$};
  \foreach \i in {2,4} \node[strip label,below=3pt] at (l\i) {$s_{\i}$};
  \node[strip label,left=3pt] at (l0) {$s_0$};
  \node[strip label,right=3pt] at (l6) {$s_6$};
  \path[use as bounding box] (-.3,-1.5) rectangle (5.75,1.2);
\end{tikzpicture}
\caption{Linear strip, $t=6$.}
\end{subfigure}\hfill
\begin{subfigure}[t]{.47\linewidth}
\centering
\begin{tikzpicture}[x=1cm,y=1cm]
  \foreach \i/\x/\y in {0/-2/0,1/-1/.75,2/-1/-.75,3/0/0,4/1/-.75,5/1/.75,6/2/0}
    \coordinate (q\i) at (\x,\y);
  \foreach \i/\j in {0/1,0/2,1/2,4/5,4/6,5/6,1/5,2/4,3/1,3/2,3/4,3/5}
    \draw[strip edge] (q\i)--(q\j);
  \draw[strip optional] (q0) .. controls (-1.2,-1.85) and (1.2,-1.85) .. (q6);
  \foreach \i in {1,2,3,4,5} \node[strip inner] at (q\i) {};
  \foreach \i in {0,6} \node[strip end] at (q\i) {};
  \foreach \i in {1,5} \node[strip label,above=3pt] at (q\i) {$s_{\i}$};
  \foreach \i in {2,4} \node[strip label,below=3pt] at (q\i) {$s_{\i}$};
  \node[strip label,above=3pt] at (q3) {$s_3$};
  \node[strip label,left=3pt] at (q0) {$s_0$};
  \node[strip label,right=3pt] at (q6) {$s_6$};
  \path[use as bounding box] (-2.45,-1.5) rectangle (2.45,1.2);
\end{tikzpicture}
\caption{Square strip.}
\end{subfigure}

\medskip
\begin{subfigure}[t]{.47\linewidth}
\centering
\begin{tikzpicture}[x=1cm,y=1cm]
  \foreach \i/\x/\y in {0/-2/0,1/-1/.75,2/-1/-.75,3/0/0,4/1/.75,5/1/-.75}
    \coordinate (h\i) at (\x,\y);
  \foreach \i/\j in {0/1,0/2,1/2,4/5,1/4,2/5,3/1,3/2,3/4,3/5}
    \draw[strip edge] (h\i)--(h\j);
  \foreach \i in {1,2,3,4,5} \node[strip inner] at (h\i) {};
  \node[strip end] at (h0) {};
  \foreach \i in {1,4} \node[strip label,above=3pt] at (h\i) {$s_{\i}$};
  \foreach \i in {2,5} \node[strip label,below=3pt] at (h\i) {$s_{\i}$};
  \node[strip label,above=3pt] at (h3) {$s_3$};
  \node[strip label,left=3pt] at (h0) {$s_0$};
  \path[use as bounding box] (-2.45,-1.2) rectangle (2.45,1.7);
\end{tikzpicture}
\caption{Semi-square strip.}
\end{subfigure}\hfill
\begin{subfigure}[t]{.47\linewidth}
\centering
\begin{tikzpicture}[x=1cm,y=1cm]
  \foreach \i/\x/\y in {1/-1.55/-.5,2/-.9/.5,3/0/1.35,4/.9/.5,5/1.55/-.5,6/0/-.9}
    \coordinate (r\i) at (\x,\y);
  \foreach \i/\j in {1/2,2/3,3/4,4/5,5/6,6/1,2/4,2/6,4/6}
    \draw[strip edge] (r\i)--(r\j);
  \foreach \i in {2,4,6} \node[strip inner] at (r\i) {};
  \foreach \i in {1,3,5} \node[strip end] at (r\i) {};
  \node[strip label,left=3pt] at (r1) {$s_1$};
  \node[strip label,above left=2pt] at (r2) {$s_2$};
  \node[strip label,above=3pt] at (r3) {$s_3$};
  \node[strip label,above right=2pt] at (r4) {$s_4$};
  \node[strip label,right=3pt] at (r5) {$s_5$};
  \node[strip label,below=3pt] at (r6) {$s_6$};
  \path[use as bounding box] (-2.45,-1.2) rectangle (2.45,1.7);
\end{tikzpicture}
\caption{Triple strip.}
\end{subfigure}
\endgroup
\caption{The four types of strips. Hollow vertices are ends and solid
vertices are internal. Dashed edges are optional; they occur only in
linear and square strips.}
\label{fig:strip-types}
\end{figure}

\begin{Lemma}\label{lem:strip-structure-revised}
Let $G$ be a connected $(claw,K_4,W_5)$-free graph of minimum degree
at least three that contains a diamond. Then $G$ is a tyre, a
pseudo-tyre, $K_{2,2,1}$, $K_{2,2,2}$, or $K_{2,2,2}-e$, or $G$
contains one of the four kinds of strips defined above.
In particular, this holds when $\Delta(G)\leq4$.
\end{Lemma}

\begin{proof}
By Lemma~\ref{lem:degree-five-wheel} we can assume $\Delta(G)\leq4$.

First suppose that $N(v)$ induces the cycle $u_1u_2u_3u_4u_1$.
If $V(G)=N[v]$, then $G=K_{2,2,1}$.
Otherwise connectedness gives a vertex $x\notin N[v]$ adjacent to a
vertex of $N(v)$.
If $x$ has just one neighbour in this cycle, or exactly two opposite
neighbours, an appropriate neighbour $u_i$ of $x$ is the centre of a
claw with leaves $x,u_{i-1},u_{i+1}$.
If $x$ has at least three neighbours in the cycle, the induced graph on
$N[v]\cup\{x\}$ is $K_{2,2,2}-e$ or $K_{2,2,2}$.
Every vertex of degree four in this graph is saturated. A vertex of
degree three cannot have an additional neighbour: its two nonadjacent
neighbours in the cycle are saturated and, together with an additional
neighbour, would form the leaves of a claw. Thus this induced graph is
all of $G$.

We may therefore suppose that $N(x)\cap N(v)=\{u_1,u_2\}$.
The vertices $u_1,u_2,v$ are saturated. If neither $u_3$ nor $u_4$ has
another neighbour, these six vertices form a semi-square strip with
end $x$. Otherwise let $z$ be an additional neighbour of one of
$u_3,u_4$. Claw-freeness forces $z$ to be adjacent to both.
The seven vertices form a square strip with ends $x,z$; importantly,
the edge $xz$ may be present.
For the remainder of the proof, assume that no vertex has a
neighbourhood inducing a four-cycle.

Let $H$ have one vertex for each triangle of $G$, two vertices of $H$
being adjacent precisely when their triangles share an edge.
No edge $ab$ belongs to three triangles: their three other vertices
would be pairwise nonadjacent, since $G$ is $K_4$-free, and would form
a claw with centre $a$. Each triangle therefore has at most three
neighbours in $H$.
If a triangle $abc$ has three neighbours, let $x,y,z$ be the other
vertices of the triangles on $ab,bc,ca$, respectively.
These vertices are distinct and each is adjacent to exactly two of
$a,b,c$, since $G$ has no $K_4$.
An edge between any two of $x,y,z$ would give a four-cycle in the
neighbourhood of their common neighbour in $\{a,b,c\}$.
Thus these six vertices induce a triple strip; its three internal
vertices $a,b,c$ are saturated. We may henceforth assume $\Delta(H)\leq2$.

We record explicitly how a path of triangles can develop.
If $T_1,\ldots,T_k$, $k\geq2$, is an induced path in $H$, its triangles
can be ordered as
\[
 T_r=\{s_{r-1},s_r,s_{r+1}\}\qquad(1\leq r\leq k).
\]
The vertices $s_0,\ldots,s_{k+1}$ are distinct, with the possible sole
exception $s_0=s_{k+1}$; that exception can occur only for $k\geq6$.
Here is a verification of this assertion. Label the first two triangles
$\{s_0,s_1,s_2\}$ and $\{s_1,s_2,s_3\}$, choosing the order of
$s_1,s_2$ so that a third triangle, if present, is
$\{s_2,s_3,s_4\}$. After triangles through
$\{s_{r-1},s_r,s_{r+1}\}$, $r\geq3$, the vertex $s_{r-1}$ already has the four neighbours
$s_{r-3},s_{r-2},s_r,s_{r+1}$. Consequently the next shared edge must
be $s_rs_{r+1}$: sharing $s_{r-1}s_{r+1}$ would force the third vertex
to be $s_{r-3}$ or $s_{r-2}$, giving an adjacency in $H$ to
$T_{r-2}$ or $T_{r-1}$, respectively. Either contradicts the induced
path condition.
The new vertex must be new, except possibly for $s_0$.
Every earlier internal vertex is already saturated; the only initial
exception $s_1$ either would acquire degree at least five or would
create an adjacency to the second triangle. Returning to $s_0$ at
$k=3$ gives a $K_4$, at $k=4$ also gives a $K_4$, and at $k=5$ gives
a four-cycle in a vertex neighbourhood. Once a return to $s_0$ occurs,
its four neighbours are $s_1,s_2,s_{k-1},s_k$; another triangle would
necessarily share an edge with the first triangle, so the induced
path cannot continue. This proves the assertion.

Suppose that a component of $H$ is a cycle of length $\ell$.
A triangle of $H$ would give a $K_4$ in $G$.
A four-cycle of $H$ gives triangles $\{s_0,s_1,s_2\}$,
$\{s_1,s_2,s_3\}$, $\{s_2,s_3,s_4\}$ and
$\{s_0,s_2,s_4\}$, and hence a four-cycle in $N(s_2)$.
For $\ell\geq5$, apply the preceding path assertion to all but the
last triangle of this cycle. If its two end-vertices are distinct,
the first and last triangles have disjoint vertex-sets, and no new
triangle can share an edge with both. Thus $s_0=s_\ell$.
For $\ell=5,6$ this identification is already excluded by the
small-return cases above. For $\ell\geq7$, the closing triangle must
be $\{s_{\ell-1},s_0,s_1\}$: choosing $s_2$ or $s_{\ell-2}$ instead
would exceed its degree bound.
The union is $C_\ell^2$, all of whose vertices have degree four;
connectedness gives $G=C_\ell^2$.

Finally, since a diamond consists of two edge-sharing triangles,
$H$ has a component with at least two vertices.
If none is a cycle, choose a path component $T_1,\ldots,T_k$,
$k\geq2$, and label its union as above; put $t=k+1$.
Every vertex $s_i$ with $2\leq i\leq t-2$ is saturated.
The vertex $s_1$ already has neighbours $s_0,s_2,s_3$.
The edge $s_0s_3$ is absent, since otherwise these four vertices
would induce a $K_4$. Any further neighbour $z$ must be adjacent to $s_0$ or $s_3$,
otherwise $s_0,s_3,z$ form the leaves of a claw centred at $s_1$.
In either case a new triangle shares an edge with $T_1$ or $T_2$,
contradicting the assumption that we have chosen an entire path component of $H$.
Thus $s_1$ has no further neighbour, and the same argument applies
to $s_{t-1}$.
If $s_0\ne s_t$, there are no further edges in this union except
possibly $s_0s_t$, and it induces a linear strip.
If $s_0=s_t$, its induced graph is a pseudo-tyre. Its repeated
end-vertex is saturated, and the other vertices have no outside
neighbours by the preceding argument. Connectedness therefore
implies that this pseudo-tyre is all of $G$.
\end{proof}

\paragraph{Colouring the exceptional graphs.}
The graphs $K_{2,2,1}$, $K_{2,2,2}$ and $K_{2,2,2}-e$ are
$3$-colourable, by assigning one colour to each partite set.
A tyre or pseudo-tyre on $t$ vertices is $3$-colourable if and only if
$t\equiv0\pmod3$. Indeed, the consecutive triples
$v_i,v_{i+1},v_{i+2}$ for $0\leq i\leq t-3$ are triangles even in a
pseudo-tyre. Hence the colour sequence is periodic with period three.
The edges $v_{t-1}v_0$ and $v_{t-2}v_0$ rule out respectively
$t\equiv1$ and $t\equiv2\pmod3$. When $3\mid t$, the periodic
colouring is valid on all edges.

\paragraph{Strip reduction.}
First test the following local obstructions:
\begin{itemize}
\item a closed linear strip with $t\equiv0\pmod3$;
\item a closed square strip.
\end{itemize}
Each is not $3$-colourable: its internal triangles force its ends to
have the same colour, in conflict with the end-edge. In either case
report this induced subgraph as a certificate and do not identify its
adjacent ends.

Otherwise define $G'$ by the following rules, leaving all unspecified
vertices and edges unchanged. Identifications suppress parallel edges.
\begin{enumerate}
\item For a linear strip with $t\equiv0\pmod3$, delete
$s_1,\ldots,s_{t-1}$ and identify its nonadjacent ends $s_0,s_t$.
\item For a linear strip with $t\not\equiv0\pmod3$, delete
$s_1,\ldots,s_{t-1}$ and add $s_0s_t$ if it is absent.
\item For a square strip with nonadjacent ends, delete
$s_1,\ldots,s_5$ and identify $s_0,s_6$.
\item For a semi-square strip, delete $s_1,\ldots,s_5$.
\item For a triple strip, delete $s_2,s_4,s_6$ and add
$s_1s_3,s_1s_5,s_3s_5$.
\end{enumerate}

\begin{Lemma}\label{lem:strip-reduction}
Let $G$ be a claw-free graph containing a strip $S$ which is not one
of the two local obstructions above, and let $G'$ be its reduced graph.
Then:
\begin{enumerate}[label=(\roman*)]
\item $G'$ is claw-free;
\item $G$ is $3$-colourable if and only if $G'$ is $3$-colourable;
\item for all positive integers $i,j,k$, if $G$ is $N_{i,j,k}$-free,
then $G'$ is $N_{i,j,k}$-free. 
\end{enumerate}
\end{Lemma}

Macekov\'a and Maffray proved
this lemma for the class of $(claw,\Phi_2)$-free graphs (compare~\cite{MM19}), where $\Phi_2$ is a graph consisting of two disjoint triangles connected by a path of length~$2$.
We follow their proof with several modifications.

\begin{proof}
We verify the three assertions
separately.

\noindent\emph{Proof of (i).}
For each end $u$ of $S$, let
$A_u=N_G(u)\setminus V(S)$. The set $A_u$ is a clique: otherwise, two
nonadjacent vertices of $A_u$, together with any neighbour of $u$ that
is an internal vertex of $S$, would be the leaves of an induced claw
with centre $u$. Such an internal neighbour exists for every end of
every strip in the definition, and it has no neighbour outside $S$.

First suppose that the reduction identifies two ends $u,v$, as happens
for a linear strip with $t\equiv0\pmod3$ and for a square strip. The
vertices $u,v$ are nonadjacent by the preliminary obstruction test, so the
identification creates no loop; repeated edges are replaced by single
edges. Let $s$ be the resulting vertex. Its neighbourhood is
$A_u\cup A_v$. This neighbourhood contains no independent set of size
three, since $A_u,A_v$ are cliques. Thus $s$ cannot be the centre of a
claw in $G'$. Any claw avoiding $s$ would already be a claw in $G$.
Finally, suppose that $s$ is a leaf of a claw whose centre is $z$, and
whose other leaves are $a,b$. The vertex $z$ is adjacent in $G$ to at
least one of $u,v$, say $u$. Since $a,b$ are nonadjacent to $s$ in
$G'$, both are nonadjacent to $u$ in $G$. Hence $z,u,a,b$ induce a claw
in $G$, a contradiction.

For a linear strip with $t\not\equiv0\pmod3$, the reduction deletes
internal vertices and possibly adds the edge $s_0s_t$. Each end has in
$G'$ a neighbourhood consisting of its external clique and the other
end, so neither end can be the centre of a claw. A claw with any other
centre would already be a claw in $G$, since the only possible added
edge joins the two ends.

For a triple strip, the retained ends $s_1,s_3,s_5$ form a triangle in
$G'$. The neighbourhood of any one of them is the union of its external
clique and the clique consisting of the other two ends. Thus no end can
be the centre of a claw. A claw with any other centre would already
occur in $G$, because all added edges join ends.

For a semi-square strip, $G'$ is an induced subgraph of $G$, and hence
is claw-free. This proves (i).

\medskip
\noindent\emph{Proof of (ii).}
The edges outside $S$ and all edges from the ends to vertices outside
$S$ are preserved, except that identified ends are represented by their
common vertex. It therefore suffices to verify exactly which colour
assignments to the ends extend over $S$.

For a linear strip, every consecutive triple $s_i,s_{i+1},s_{i+2}$ is
a triangle. Consequently every proper $3$-colouring satisfies
$g(s_{i+3})=g(s_i)$ wherever both sides are defined. Thus its colour
sequence is obtained by repeating a permutation $(a,b,c)$ of the three
colours. In particular, the two ends have the same colour exactly when
$t\equiv0\pmod3$. Conversely, any common colour assigned to the ends
when $t\equiv0\pmod3$, and any pair of distinct colours assigned to
the ends otherwise, extends to such a periodic colouring: select the
remaining entries of $(a,b,c)$ accordingly. Any optional edge $s_0s_t$
is compatible with this colouring: the preliminary test has already
excluded its presence when $t\equiv0\pmod3$. These are precisely the constraints imposed by
identifying the ends or joining them by an edge, respectively.

For a square strip, the neighbours $s_1,s_2,s_4,s_5$ of $s_3$ induce
the cycle $s_1s_2s_4s_5s_1$. They must alternate between the two colours
different from the colour of $s_3$. Hence $s_1,s_4$ have the same
colour, as do $s_2,s_5$, and the triangles $s_0s_1s_2$ and
$s_6s_4s_5$ force $s_0,s_6$ to have the colour of $s_3$. Conversely,
any common colour $a$ assigned to the two ends extends by the pattern
\[
 (g(s_0),\ldots,g(s_6))=(a,b,c,a,b,c,a),
\]
where $a,b,c$ are distinct. Thus identification of the ends expresses
exactly the required constraint.

For a semi-square strip, any colour $a$ assigned to its only end $s_0$
extends by
\[
 (g(s_0),\ldots,g(s_5))=(a,b,c,a,c,b),
\]
where $a,b,c$ are distinct. Deleting its internal vertices therefore
preserves $3$-colourability in both directions.

For a triple strip, $s_2,s_4,s_6$ form a triangle. Each end is adjacent
to two vertices of that triangle, so every proper $3$-colouring satisfies
\[
 g(s_1)=g(s_4),\qquad
 g(s_3)=g(s_6),\qquad
 g(s_5)=g(s_2).
\]
The ends therefore have pairwise distinct colours. Conversely, any
assignment of pairwise distinct colours to $s_1,s_3,s_5$ extends by
these equalities. Replacing the internal triangle by the triangle on
the ends imposes precisely the same constraint.

In each case, restricting a colouring of $G$ yields a colouring of
$G'$, and the displayed assignments lift a colouring of $G'$ to one
of $G$. This proves (ii).

\medskip\noindent\emph{Proof of (iii).}
In fact, the conclusion in (iii) holds also when $S$ is a diamond.
Fix positive integers $i,j,k$, and suppose that $G'$ contains an induced
copy $F$ of $N_{i,j,k}$. We show that $G$ also contains an induced copy
of $N_{i,j,k}$. Observe that for every end $x$ of a strip, its neighbours outside the strip form a
clique. 

First suppose that the reduction deletes the interior of a linear
strip and adds the edge $xy$ between its ends. If $xy$ was already
present, or if $F$ does not use the added edge, then $F$ is an induced
subgraph of $G$. Otherwise, $xy$ cannot be an edge of the central
triangle of $F$: the third triangle vertex and the first vertex of
the arm rooted at $x$ would be two nonadjacent neighbours of $x$
outside the strip. Thus $xy$ lies on an arm of $F$. Replace this edge
by an induced $x$--$y$ path in the strip. Its internal vertices have
no neighbours outside the strip, so this produces an induced
generalised net with the same central triangle and one longer arm.
Truncating that arm gives the required induced $N_{i,j,k}$ in $G$.

Next suppose that the ends $x,y$ of a linear or square strip are
identified to a vertex $z$. Write
$A=N_G(x)\setminus V(S)$ and $B=N_G(y)\setminus V(S)$;
both sets are cliques, and $N_{G'}(z)=A\cup B$.
If $z\notin V(F)$, there is nothing to prove. If $z$ is the end of
an arm of $F$, replace it by either $x$ or $y$ adjacent to its unique
neighbour in $F$. If $z$ is internal to an arm, its two neighbours
in $F$ are nonadjacent, so one belongs to $A\setminus B$ and the
other to $B\setminus A$. Replace $z$ by an induced $x$--$y$ path
in the strip, assigning its ends to these two neighbours.
Finally, if $z$ lies in the central triangle of $F$, let $p,q$ be
the other triangle vertices and let $r$ be its neighbour on its arm.
Since $r$ is nonadjacent to $p,q$, the clique containing $r$ contains
neither $p$ nor $q$. After interchanging $x,y$ if necessary, we have
$p,q\in A\setminus B$ and $r\in B\setminus A$.
Use $x,p,q$ as the central triangle and replace the edge $zr$ by
an induced $x$--$y$ path followed by $yr$.
In both of the latter cases only one arm becomes longer; no extra
edges arise because the internal vertices of the connecting path
have no neighbours outside the strip. Truncation again gives an
induced $N_{i,j,k}$. This argument includes a linear strip with
$t=3$, that is, a diamond.

A semi-square reduction only deletes vertices, so preservation is
immediate.

It remains to consider a triple strip. Put $T=\{s_1,s_3,s_5\}$;
these vertices form a triangle in $G'$ and are independent in $G$.
If $|V(F)\cap T|\leq1$, then $F$ is already induced in $G$.
If $|V(F)\cap T|=2$, their edge cannot belong to the central
triangle of $F$, by the same external-neighbourhood argument as
above. It therefore lies on an arm. Replace it by the two-edge
path through their common neighbour in $\{s_2,s_4,s_6\}$ and
truncate the longer arm.
If $|V(F)\cap T|=3$, then $T$ is the central triangle of $F$.
Replace this triangle by $\{s_1,s_2,s_6\}$, keep the arm rooted
at $s_1$, attach the old arm at $s_3$ to $s_2$ through $s_3$,
and attach the old arm at $s_5$ to $s_6$ through $s_5$.
The edge list of the triple strip shows that the resulting graph
is an induced generalised net: the latter two arms have each
been lengthened by one edge. Truncating them finishes the proof.
\end{proof}

Unlike the structural lemma, the reduction lemma does not require
$K_4$-freeness, $W_5$-freeness, or any degree bounds.
Since these properties need not survive a reduction,
the preprocessing steps must be reapplied before the
structural lemma is used again.

\subsection{Iteration of the reductions}

\begin{theorem}[Reduction to diamond-free graphs]
\label{thm:diamond-elimination}
Let $G$ be a claw-free graph. Using the reductions above, one can
either establish that $G$ is not $3$-colourable, or obtain a possibly
empty $(K_4,claw,diamond)$-free graph $F$ such that
\[
 G\text{ is $3$-colourable}\quad\Longleftrightarrow\quad
 F\text{ is $3$-colourable}.
\]
Moreover, $|V(F)|\leq |V(G)|$, every nonempty component of $F$ has
minimum degree at least three and maximum degree at most four, and,
simultaneously for all positive integers $i,j,k$,
\[
 G\text{ is $N_{i,j,k}$-free}\quad\Longrightarrow\quad
 F\text{ is $N_{i,j,k}$-free}.
\]
In the first alternative, the negative answer is witnessed by the
reduction sequence ending in a graph containing $K_4$ or $W_5$, a tyre or
pseudo-tyre of order not divisible by three, a closed linear strip
whose parameter $t$ is divisible by three, or a closed square strip.
In the second alternative, every proper $3$-colouring of $F$ can be
extended, by reversing the reductions, to a proper $3$-colouring of $G$.
\end{theorem}

\begin{proof}
Work with the whole current graph, treating its components separately.
Delete vertices of degree at most two until none remains. Such a
deletion preserves $3$-colourability, and a colouring is extended
backwards by choosing a colour absent from the at most two already
coloured neighbours. If a $K_4$ or $W_5$ is found at any stage, stop with a
negative answer.

Suppose that a remaining component $C$ contains a diamond. It is
connected, (claw,$K_4$,$W_5$)-free, and has minimum degree at least three, so
Lemma~\ref{lem:strip-structure-revised} applies. If $C$ is one of
$K_{2,2,1}$, $K_{2,2,2}$, or $K_{2,2,2}-e$, delete the whole
component and retain its colouring by the three parts. If $C$ is a
tyre or pseudo-tyre, its order determines $3$-colourability: delete
it and retain its periodic colouring when its order is divisible
by three, and otherwise stop with a negative answer.

In every remaining case $C$ contains a strip. If this is one of the
two closed-strip obstructions, stop with a negative answer. Otherwise
apply Lemma~\ref{lem:strip-reduction}. Each other strip reduction strictly
decreases the number of vertices and preserves $3$-colourability.
After each reduction, repeat the degree-at-most-two deletions before
applying the structural lemma again.

Every nonterminal step deletes at least one vertex. Thus the process
terminates. If it has not given a negative answer, the final graph
$F$ contains neither a $K_4$ nor a diamond and has no vertex of degree
at most two. It is claw-free by Lemma~\ref{lem:strip-reduction} and
the hereditary nature of claw-freeness. Lemma~\ref{lem:degree-five-wheel}
then gives maximum degree at most four, because every degree-five
vertex would have a wheel, and hence a diamond, in its closed
neighbourhood.

All the applied operations preserve $3$-colourability in both
directions. Deleting a known $3$-colourable component is legitimate
because the components are coloured independently. These observations
also describe how to reconstruct a colouring of the input. Every
deletion takes an induced subgraph, while every strip reduction
preserves the exclusion of each $N_{i,j,k}$ by
Lemma~\ref{lem:strip-reduction}. This proves the simultaneous
preservation assertion and completes the proof.
\end{proof}

\section{Algorithmic consequences}\label{sec:algorithmic-consequences}
The reductions are effective in polynomial time. This matters because
removing diamonds does not by itself make $3$-colourability tractable:
the diamond-free class already contains NP-complete instances. What our
results provide is a polynomial-time transfer of the problem to that
class while preserving the specified generalised-net exclusion.

\begin{proposition}\label{prop:polynomial-diamond-elimination}
The procedure in Theorem~\ref{thm:diamond-elimination} can be carried
out in polynomial time. In its second alternative, a triangle-free
subcubic graph $H$ with $F=L(H)$ can also be constructed in polynomial
time, with $|E(H)|=|V(F)|$. A $3$-edge-colouring of $H$ can then be
converted into a $3$-colouring of the original graph in polynomial time.
\end{proposition}
\begin{proof}
The reductions decrease the number of vertices, so at most $|V(G)|$
nonterminal steps are needed. Detecting a $K_4$, a $W_5$, a diamond, or a strip
of one of the three bounded orders is polynomial: one enumerates the
corresponding vertex sets and checks their edges and external
neighbourhoods. The potentially unbounded linear strips do not require
an enumeration of paths. Follow the proof of
Lemma~\ref{lem:strip-structure-revised}: after the degree-five,
four-cycle-neighbourhood and triple-strip cases have been treated,
construct the graph whose vertices are triangles and whose edges join
triangles sharing an edge. Its relevant components are paths or
cycles. Following one such component produces a linear strip, a tyre
or a pseudo-tyre in polynomial time. Thus the exceptional graphs and
all required reduction locations can be found in polynomial time.
The reductions and the recorded colouring extensions are polynomial
as well.

The root graph construction and its polynomial running time are given in the
proof and discussion of Theorem~\ref{thm:linegraphs}. It produces
$|E(H)|=|V(F)|$. Edge-colourings of $H$ correspond to vertex-colourings
of $F$, which can then be extended to the original graph by reversing the reductions described in
Theorem~\ref{thm:diamond-elimination}.
\end{proof}

\begin{corollary}\label{cor:net-edge-colouring-reduction}
Fix positive integers $i,j,k$. For a claw-free $N_{i,j,k}$-free input
graph, the procedure described in Theorem~\ref{thm:diamond-elimination} either establishes non-$3$-colourability
by one of its terminal obstructions, or reduces the problem to
$3$-edge-colourability of a triangle-free subcubic graph containing no
ordinary subgraph isomorphic to $S_{i+1,j+1,k+1}$.
\end{corollary}
\begin{proof}
In the second alternative, Theorem~\ref{thm:linegraphs} gives
$F=L(H)$ for a triangle-free subcubic graph $H$. Proper vertex
colourings of $L(H)$ are exactly proper edge colourings of $H$.
The forbidden-subgraph assertion follows from
Lemma~\ref{lem:net-transfer}.
\end{proof}

\begin{corollary}\label{cor:complexity-transfer}
For every fixed choice of positive integers $i,j,k$, the following
three decision problems are equivalent under polynomial-time Turing reductions:
\begin{enumerate}
\item $3$-colourability of $(claw,N_{i,j,k})$-free graphs;
\item $3$-colourability of $(claw,diamond,K_4,N_{i,j,k})$-free graphs;
\item $3$-edge-colourability of triangle-free subcubic graphs containing
no ordinary subgraph isomorphic to $S_{i+1,j+1,k+1}$.
\end{enumerate}
More precisely, the first problem reduces in polynomial time to an
immediate negative answer or a single instance of the second, while
the second and third are polynomial-time equivalent through the
line-graph and root graph constructions.
\end{corollary}
\begin{proof}
Proposition~\ref{prop:polynomial-diamond-elimination} and
Theorem~\ref{thm:diamond-elimination} give the first reduction; the
reverse reduction follows from the inclusion of the corresponding graph classes. The
line-graph construction, the root graph construction in the proof of Theorem~\ref{thm:linegraphs}, and Lemma~\ref{lem:net-transfer} give both reductions between
the second and third problems.
\end{proof}

\begin{corollary}\label{cor:two-tractable-net-classes}
The $3$-colourability problem is polynomial-time solvable on each of
the classes of $(claw,N_{1,1,3})$-free graphs and
$(claw,N_{2,2,2})$-free graphs.
\end{corollary}
\begin{proof}
Work componentwise. For an $N_{1,1,3}$-free input, apply
Proposition~\ref{prop:polynomial-diamond-elimination}.
The remaining graph is $K_4$-free, so Theorem~\ref{thm::N113}
decides $3$-colourability by the presence of the fixed graph $B_{10}$.
This graph is not $3$-colourable by its overfull root graph, as explained in
Section~\ref{sec:exceptional-families}. Testing for a fixed ordinary subgraph is polynomial by
enumerating the images of its vertices.

For $N_{2,2,2}$, Bartz, Pil\'sniak, Prorok and Schiermeyer proved
polynomial-time decidability for $(claw,diamond,N_{2,2,2})$-free
graphs~\cite[Corollary~15]{BPPS26}; their root graph version is
\cite[Corollary~14]{BPPS26}. Corollary~\ref{cor:complexity-transfer}
therefore removes the diamond-free hypothesis. The cited algorithm
uses both classifications, with and without $C_5$, after the
edge reductions of Lemma~\ref{lem:edge-reductions}. Preservation of
$N_{2,2,2}$ by the strip reductions is sufficient for this application;
no preservation of $C_5$-freeness is required.
\end{proof}

The transfer also applies to constructive algorithms: whenever a
solver for the residual instance returns a colouring, the recorded
extensions reconstruct a colouring of the input in polynomial time.
If that solver is certifying, in the sense exemplified by
Bruce, Ho\`ang and Sawada~\cite{BHS}, the reduction sequence can be
included with its final certificate. Each strip and each transformation
can be checked in polynomial time. A negative certificate for the
residual graph then certifies the input through the equivalences,
while a positive answer is witnessed by the reconstructed colouring.
For every positive triple $(i,j,k)$, our contribution is a polynomial
reduction preserving the net exclusion. Deciding the residual
diamond-free instances requires further structural information, as
supplied by the cited classifications in the two cases above.

\end{document}